\documentclass[15pt,a4paper]{article}
\usepackage{amscd,amsmath,amsthm}
\usepackage{amssymb}
\usepackage{amsfonts}
\usepackage{color,soul}
\usepackage{float}
\usepackage{soul}
\usepackage{changes}
\usepackage[all]{xy}
\usepackage{xypic}
\soulregister{\cite}7
\newtheorem{theorem}{Theorem}[section]
\newtheorem{lemma}[theorem]{Lemma}

\newtheorem{corollary}[theorem]{Corollary}
\newtheorem{proposition}[theorem]{Proposition}

\newtheorem{definition}{Definition}[section]

 \input amssym.def
\input amssym.tex

\def\bc{\begin{center}}
\def\ec{\end{center}}

\begin{document}
\title{A ring-theoretic perspective on Laurent \\phenomenon algebras
\thanks{Project supported by the National Natural Science Foundation of China (No. 12131015 and No. 12671052) and Xihua University Talent Introduction Program (Z241039)}}
\author{Wanwan Jia\thanks{jiawanwan919@163.com; School of Sciences, Xihua University, Chengdu, Sichuan 610039, PR China}~~~~~~~Fang Li\thanks{Corresponding author. fangli@zju.edu.cn;  School of Mathematical Sciences, Zhejiang University, Hangzhou, Zhejiang 310058, PR China} }
\date{October 25, 2026}
\maketitle
\begin{abstract}
In this paper, we study the ring theoretic characterizations of Laurent phenomenon algebras (briefly, LP algebras).  First, we obtain the unit group  of LP algebras and show that all cluster variables are irreducible when all exchange polynomials are nontrivial. Second, we characterize the unique factorization of LP algebras through the Laurent phenomenon. Then, we give a criterion for a LP algebra to be a unique factorization domain. In addition, under the condition that the LP algebra is equal to its lower bound, we give a sufficient condition for the LP algebra to be a unique factorization domain. Finally, we show the unique factorization of  upper LP algebras when the exchange polynomials are consistent with the corresponding exchange Laurent polynomials.

\end{abstract}


\section{Introduction and preliminaries}

\subsection{Introduction}

~~~~The theory of cluster algebras was introduced by Fomin and Zelevinsky to study the canonical bases of quantum groups and the total positivity of algebraic groups. Roughly speaking, cluster algebras are commutative algebras generated by cluster variables, where these variables are grouped into overlapping finite sets with the same cardinality. We refer to these sets as clusters, and the cardinality of the set is called the rank of the cluster algebra.
 Clusters and exchange polynomials can form the seeds of a cluster algebra. Given a seed, we can obtain another cluster by replacing a variable in the cluster, while the exchange polynomial also changes accordingly. This operation is known as seed mutation. It should be noted that in cluster algebras, exchange polynomials are binomials. Cluster algebras are closely related to many branches of mathematics, such as combinatorics, root systems, quiver representation theory, quantum groups, Poisson geometry etc.

Fomin and Zelevinsky proved an important property called the Laurent phenomenon in \cite{FZ1,FZ3}. This means that any cluster variable in a cluster algebra can be expressed as a Laurent polynomial of the initial cluster variables. In \cite{LP}, Lam and Pylyavskyy introduced the concept of Laurent phenomenon algebras by adjusting the binomials in cluster algebras to be irreducible polynomials. As a generalization of cluster algebras, they retain the Laurent phenomenon. Similarly, Laurent phenomenon algebras also have concepts such as cluster variables, exchange polynomials, seeds, and mutations. In \cite{sur}, the authors proved that orientable and non-orientable un-punctured marked surfaces have an associated Laurent phenomenon algebra. \cite{linear} studies Laurent phenomenon algebras with a linear initial seed arising from a graph. In \cite{DL}, the authors discuss some basic properties of Laurent phenomenon algebras.

When discussing cluster algebras and Laurent phenomenon algebras, people often focus more on their cluster structures rather than the structural properties of the rings themselves. We know that the ring-theoretic properties of polynomial rings, as commutative rings, influence the algebraic geometric structure of polynomials. Therefore, whether it is a Laurent phenomenon algebra or a cluster algebra, as special commutative rings under the generalization of polynomial rings, their ring-theoretic properties may have significant implications for the corresponding objects of algebraic geometry research. This is also an important motivation for us to focus on the ring-theoretic properties of cluster algebras and Laurent phenomenon algebras.

In fact, both cluster algebras and Laurent phenomenon algebras, as subalgebras of fields, are necessarily integral domains. Therefore, considering their unique factorization properties is meaningful. In terms of the ring properties of cluster algebras, the invertible elements, irreducible elements, and unique factorization properties of geometric cluster algebras were discussed in \cite{factorial}. In addition, the unique factorization properties of acyclic cluster algebras \cite{acyclic}, Dynkin A, D, E type cluster algebras \cite{acyclic}, and upper cluster algebras of geometric types \cite{upper} have also been studied. Since an integral domain is a unique factorization domain if and only if it is a Krull domain with a trivial class group, the class group and unique factorization properties of cluster algebras are discussed in \cite{ELS}, characterizing the unique factorization of Dynkin-type cluster algebras. Therefore, it is necessary to investigate the ring-theoretic properties of Laurent phenomenon algebras and upper Laurent phenomenon algebras, such as invertible elements, irreducible elements, and especially unique factorization.

It should be noted that the discussion of ring-theoretic properties relies on the Laurent phenomenon and algebraic independence of cluster variables. Thus, the methods to prove the ring-theoretic properties of Laurent phenomenon algebras can be discussed similarly to those used for cluster algebras. However, the exchange polynomials and mutations of Laurent phenomenon algebras  usually are different from those of cluster algebras. Specifically, Laurent phenomenon algebras, in fact, perform mutations via exchange Laurent polynomials rather than binomials.  Laurent phenomenon algebras lack the notion of acyclicity and seed coprimeness. So in order to prove their ring-theoretic properties, we need to adjust some conditions and handle exchange Laurent polynomials accordingly.

\subsection{Preliminaries}

~~~~Lam and Pylyavskyy introduced the Laurent phenomenon algebras (short for {\em LP algebras})  in \cite{LP}. This subsection follows their work.

Before defining a LP algebra, we introduce the following notation.

(i) If $f$ is a Laurent polynomial involving a variable $x$, we denote it by $x\in f$.

(ii) If $f$ and $g$ are two Laurent polynomials where $f$ involves a variable $x$,
we denote by $f\mid_{x\leftarrow g}$ the expression obtained by substituting $g$ for $x$ in $f$.

Recall that an \textbf{ integral domain} is a non-zero commutative ring without zero divisors. An integral domain $R$ is \textbf{factorial} if the following hold: (1) every nonzero non-invertible element $a\in R$ can be written as a product $a=p_{1}p_{2}\cdots p_{r}$ of finitely many irreducible elements $p_{i}\in R$. (2) If  $a=p_{1}p_{2}\cdots p_{r}=q_{1}q_{2}\cdots q_{t}$ with irreducible elements $p_{i}, q_{j}\in R$ for all $i$ and $j$, then $r=s$ and there is a permutation $\sigma$ of $\{1,\cdots,r\}$ such that $p_{i}$ is an associate of $q_{\sigma(i)}\in R$ for all $i$.

Let $S$ be a factorial coefficient ring over $\mathbb{Z}$ and $\mathcal{F}$ the rational field in $n\geq 1$ independent variables over the field of fractions Frac($S$).  Similar to cluster algebras, LP algebras also have the concepts of seed and mutation.
\begin{definition}
A LP \textbf{seed} in $\mathcal{F}$ is a pair (\textbf{x},\textbf{F}) where

(i)~~\textbf{x}=$\{x_{1},\cdots,x_{n}\}$ is a transcendence basis for $\mathcal{F}$ over Frac($S$). The variables $x_{1},\cdots,x_{n}$ are called \textbf{cluster variables} and the set \textbf{x} is called a \textbf{cluster}.

(ii)~~$F=\{F_{1},\cdots,F_{n}\}$ is a collection of irreducible polynomials in $S[x_{1},\cdots,x_{n}]$ such that $x_{i}\nmid F_{j}$ and $x_{i}\notin F_{i}$.
The polynomials $F_{1},\cdots,F_{n}$ are called \textbf{exchange polynomials}.
\end{definition}

Before introducing the mutation process, we first give the definition of exchange Laurent polynomials.

\begin{definition}
For each seed (\textbf{x},\textbf{F}), where $F=\{F_{1},\cdots,F_{n}\}$, we define a collection $\hat{F}=\{\hat{F}_{1},\cdots,\hat{F}_{n}\}$ by
$\hat{F}_{i}=\frac{F_{i}}{x_{1}^{a_{1}}\cdots x_{i-1}^{a_{i-1}}x_{i+1}^{a_{i+1}}\cdots x_{n}^{a_{n}}}$, where $a_{j}\in \mathbb{Z}_{\geq 0}$
is maximal such that $F_{j}^{a_{j}}$ is divisible by $F_{i}\mid _{x_{j}\leftarrow \frac{F_{j}}{x}}$ as an element of $S[x_{1},\cdots,x_{j-1},x^{-1},x_{j+1},\cdots,x_{n}]$. We call the Laurent polynomials $\hat{F}_{1},\cdots,\hat{F}_{n}$
\textbf{exchange Laurent polynomials} or \textbf{normalized exchange polynomials}.
\end{definition}

Then we have
$$\hat{F}_{i}\mid_{x_{j}\leftarrow \frac{F_{j}}{x}}=\frac{F_{i}}{x_{1}^{a_{1}}\cdots x_{i-1}^{a_{i-1}}x_{i+1}^{a_{i+1}}\cdots x_{n}^{a_{n}}}\mid _{x_{j}\leftarrow \frac{F_{j}}{x}}=\frac{F_{i}\mid_{x_{j}\leftarrow \frac{F_{j}}{x}}}{x_{1}^{a_{1}}\cdots (\frac{F_{j}}{x})^{a_{j}}\cdots x_{i-1}^{a_{i-1}}x_{i+1}^{a_{i+1}}\cdots x_{n}^{a_{n}}}$$
 is divisible by $F_{j}$ in $S[x_{1}^{\pm},\cdots,x_{j-1}^{\pm},x^{\pm},x_{j+1}^{\pm},\cdots,x_{n}^{\pm}]$.

 By the definition of $\hat{F}_{i}$, $\{\hat{F}_1,\cdots,\hat{F}_n\}$ can be obtained uniquely from $\{F_1,\cdots,F_n\}$.
 The following proposition shows that $\{F_1,\cdots,F_n\}$ can also be determined uniquely by $\{\hat{F}_1,\cdots,\hat{F}_n\}$.

 \begin{proposition}\cite{LP}
  For each seed (\textbf{x},\textbf{F}), the collection $\{\hat{F}_1,\cdots,\hat{F}_n\}$ and $\{F_1,\cdots,F_n\}$ determine each other uniquely.
 \end{proposition}

 Now, we give the definition of mutation.
\begin{definition}
Let (\textbf{x},\textbf{F}) be a seed, and $1\leq k\leq n$. We define the \textbf{mutation} of (\textbf{x},\textbf{F}) in \textbf{direction} $\textbf{k}$
$$\mu_{k}(\textbf{x},\textbf{F})=(\textbf{x}',\textbf{F}')=(\{x_{1}',\cdots,x_{n}'\},\{F_{1}',\cdots,F_{n}'\})$$
where
\begin{align*}
\begin{split}
x_{j}'= \left \{
\begin{array}{ll}
 x_{j},                    & if~j\neq k\\
 \frac{\hat{F}_{j}}{x_{k}},     &if~ j=k
\end{array}
\right.
\end{split},
\begin{split}
F_{j}'= \left \{
\begin{array}{ll}
 F_{j},                    & if~x_k\notin F_j \\
 H_jM,     & if~x_k\in F_j
\end{array}
\right.
\end{split}.
\end{align*}
Here for $x_k\in F_j$, $F_j'$ is obtained by the following steps:

(i)Define $G_j=F_j\mid _{x_{k}\leftarrow \frac{\hat{F}_{k}\mid_{x_{j}\leftarrow 0}}{x_{k}'}}.$

(ii)Define $H_j$ to be $G_j$ with all common factors with $\hat{F}_{k}\mid_{x_{j}\leftarrow 0}$ removed.

(iii)Define $F_j'= H_jM$, where $M$ is a Laurent monomial in $S[x_1'^{\pm},\cdots,x_n'^{\pm}]$ such that
$F_j' \in S[x_1',\cdots,x_n']$ and is not divisible by variables $x_1',\cdots,x_n'$. Then $F_j'$ is defined only up to a unit in $S$.
 \end{definition}

The well-definedness of step (i) follows from the following proposition.
 \begin{proposition}\cite{LP}
 If  $x_k\in F_j$, then $x_{i}\notin \frac{F_{k}}{\hat{F}_{k}} $, which means that $\hat{F}_{k}\mid_{x_{j}\leftarrow 0}$ is well-defined.
 \end{proposition}

\begin{lemma}\cite{LP}\label{mutation}
Suppose
$$\mu_{k}(\textbf{x},\textbf{F})=(\textbf{x}',\textbf{F}')=(\{x_{1}',\cdots,x_{n}'\},\{F_{1}',\cdots,F_{n}'\}).$$
Then $\hat{F}_{k}=\hat{F}_{k}'.$
\end{lemma}

To show that $\mu_{k}(\textbf{x},\textbf{F})$ is a LP seed, it is necessary to ensure that the new polynomials are irreducible in the new polynomial ring.
The following proposition shows that mutation at $k$ gives a valid LP seed.

 \begin{proposition}\cite{LP}
 Let (\textbf{x},\textbf{F}) be a LP seed. Then $\mu_{k}(\textbf{x},\textbf{F})$ is a valid LP seed.
  \end{proposition}

 The LP seed mutation is only well-defined up to units in $S$. Similar to cluster algebras, the mutation in LP algebras is an involution in the following sense.
  \begin{proposition}\cite{LP}
   If $(\textbf{x}',\textbf{F}')$ is obtained from $(\textbf{x},\textbf{F})$ by mutation in direction $k$, then $(\textbf{x},\textbf{F})$ can be obtained from $(\textbf{x}',\textbf{F}')$ by mutation in direction $k$.
   \end{proposition}

   Let $\mathbb{T}_{n}$ denote the $n$-regular tree, and we can define the seed pattern as follows.
\begin{definition}
A seed pattern $\mathcal{S}$ on a factorial coefficient ring $S$ refers to placing a seed $t$ (also denoted by $t$) at each vertex $t$ of the $n$-regular tree $\mathbb{T}_{n}$, such that for any edge $\xymatrix@C=0.75cm{t \ar@{-}[r]^{k} & t'}$ in $\mathbb{T}_{n}$, there exists a mutation relation $t' = \mu_{k}(t)$.
\end{definition}
   \begin{definition}
  Let $\mathcal{S}$ be a seed pattern on the ring $S$. Let $\mathcal{X}=\{x_{i;t}\mid 1\leq i\leq n,t\in\mathbb{T}_{n}\}$ be the set of all cluster variables in the seed pattern. Define the {\bf Laurent phenomenon algebra}  $\mathcal{A}$ as the $S$-subalgebra of $\mathcal{F}$ generated by $\mathcal{X}$.
    \end{definition}

   \begin{definition}
 Two seeds $t=(\textbf{x},\textbf{F})$ and $t'=(\textbf{x}',\textbf{F}')$ are called \textbf{equivalent} if for each $1\leq i\leq n$, the following two conditions hold:
(i) $x_{i}=s_{i}x_{i}'$, where $s_{i}\in S^{\times}$;
(ii) $F_{i}=s_{i}'F_{i}'$, where $s_{i}'\in S^{\times}$;
   \end{definition}
   According to the definition of LP algebra mutations, the seeds of LP algebras cannot be uniquely determined like those of cluster algebras. The following lemma shows that LP algebras generated by the same initial seed are identical as rings.
    \begin{lemma}\cite{LP}
     Let $\mathcal{A}(t)$ and $\mathcal{A}(t')$ be two LP algebras generated by the same seed $t$. Then, each seed in $\mathcal{A}(t)$ is equivalent to some seed in $\mathcal{A}(t')$, and conversely, each seed in $\mathcal{A}(t')$ is equivalent to some seed in $\mathcal{A}(t)$. As a subring of $\mathcal{F}$, the commutative ring $\mathcal{A}(t) = \mathcal{A}(t')$.
    \end{lemma}
  We introduce the important property of LP algebras which is called the {\bf Laurent phenomenon}.
    \begin{theorem}\cite{LP}
  Let $\mathcal{A}$ be a LP algebra, and let $t = (\textbf{x}, \textbf{F})$ be a seed of $\mathcal{A}$.
 Then every cluster variable of $\mathcal{A}$ is an element of the Laurent polynomial ring $L(t) = S[x_{1;t}^{\pm}, \cdots, x_{n;t}^{\pm}]$. That is, every cluster variable can be expressed as a Laurent polynomial in some seed.
    \end{theorem}

    \begin{theorem}\cite{LP}
The principal coefficient algebras are LP algebras.
    \end{theorem}

    \begin{definition}
Given a LP seed \( t_{0} = (\mathbf{x}_{0}, \mathbf{F}_{0}) \), where \( \mathbf{x}_{0} = \{x_{1}, \cdots, x_{n}\} \), we define its upper bound \( \mathcal{U}(t_{0}) \) and lower bound \( \mathcal{L}(t_{0}) \) as follows:
\[\mathcal{U}(t_{0}) = \bigcap_{i=0}^{n} L(t_{i}), \quad \quad \quad \mathcal{L}(t_{0}) = S[x_{1}, x_{1}', \cdots, x_{n}, x_{n}'],\]
where \( t_{i} = \mu_{i}(t_{0}) \), \( x'_{i} = \mu_{i}(x_{i}) \) for \( 1 \leq i \leq n \), and \( L(t_{i}) = S[x_{1;t_{i}}^{\pm}, \cdots, x_{n;t_{i}}^{\pm}] \).
\end{definition}
\begin{definition}
Given a LP seed \( t = (\mathbf{x}, \mathbf{F}) \), define the upper LP algebra \( \mathcal{\bar{A}} = \mathcal{\bar{A}}(t) \) as the intersection of the upper bounds \( \mathcal{U}(t') \) for all seeds \( t' \) that are mutation-equivalent to \( t \).
\end{definition}

In this way, the upper LP algebra $\mathcal{\bar{A}}$ can be expressed as follows:
$$\mathcal{\bar{A}}=\mathcal{\bar{A}}(\mathcal{S})=\bigcap_{t\in \mathbb{T}_{n}}L(t),$$
where $L(t)=S[x_{1;t}^{\pm},\cdots,x_{n;t}^{\pm}]$.

According to the Laurent phenomenon, $\mathcal{L}(t)\subseteq \mathcal{A}(t)\subseteq\mathcal{\bar{A}}(t)\subseteq \mathcal{U}(t)$.

In \cite{DL}, the authors proved that the upper bound $\mathcal{U}(t_{0})$ remains invariant under variation under the condition that each exchange polynomial coincides with its exchange Laurent polynomial.
\begin{theorem} \cite{DL}
 Let \( t \) and \( t' \) be two mutation-equivalent seeds of a LP algebra \( \mathcal{A} \). Assume that their exchange polynomials coincide with the corresponding exchange Laurent polynomials. Then the corrosponding upper bounds coincide, i.e., \( \mathcal{U}(t) = \mathcal{U}(t') \).
\end{theorem}
\begin{corollary} \cite{DL}\label{A=U}
Assume the exchange polynomials of all seeds mutation-equivalent to a seed \( t_{0} = (\textbf{x}_{0}, \textbf{F}_{0}) \) in a LP algebra \( \mathcal{A} \) coincide with the corresponding exchange Laurent polynomials.
 Then, \( \mathcal{\bar{A}} = \mathcal{U}(t_{0}) \).
\end{corollary}
This corollary indicates that, in some cases, upper LP algebras can be expressed as the intersection of $n+1$ Laurent polynomials.

\section{Invertible elements and irreducible elements of LP algebras}

~~~~~In this section, we assume all $\hat{F}_{i}\notin S$. That is, all exchange Laurent polynomials are non-trivial.
For a ring with identity $R$, denote by $R^{\times}$ the unit group of $R$, consisting of invertible elements of $R$.

\begin{lemma}\cite{factorial}\label{L(t)}
For any seed $t=(\textbf{x,F})$ of $\mathcal{F}$, we have
$$L(t)^{\times}=S[x_{1}^{\pm},x_{2}^{\pm},\cdots,x_{n}^{\pm}]^{\times}=\{sx_{1}^{r_{1}}x_{2}^{r_{2}}\cdots x_{n}^{r_{n}}|s\in S^{\times}, r_1,\cdots,r_n\in \mathbb{Z}\}.$$
\end{lemma}
\begin{proof}
Consider the Laurent polynomial ring $S[x_{1}^{\pm}]$. If $f(x_{1})=\sum\limits_{i=r}^{s}a_{i}x_{1}^{i}\in S[x_{1}^{\pm}]^{\times}$, where $a_{r}\neq 0, r\leq s$,
then there exists $g(x_{1})=\sum\limits_{j=p}^{q}b_{j}x_{1}^{j}\in S[x_{1}^{\pm}]^{\times}$, where $b_{p}\neq 0, p\leq q$, such that $f(x_{1})g(x_{1})=1$. Because the highest and lowest degrees of  $f(x_{1})g(x_{1})$ are equal to $0$, we have $r+p=s+q=0$. Since
$ r\leq s, p\leq q$, we have $r=s$ and $p=q$. Therefore $f(x_{1})=a_{r}x_{1}^{r},g(x_{1})=b_{p}x_{1}^{p}$. Since $f(x_{1})g(x_{1})=1$, we have $a_{r}b_{p}=1$. Then $a_{r}\in S^{\times}$.
 It means that $$S[x_{1}^{\pm}]^{\times}=\{sx_{1}^r|s\in S^\times, r\in \mathbb{Z}\}.$$
 Since $S[x_{1}^{\pm},x_{2}^{\pm},\cdots,x_{n}^{\pm}]=(S[x_{1}^{\pm},x_{2}^{\pm}, \cdots,x_{n-1}^{\pm}])[x_{n}^{\pm}]$, using induction on $n$, we have

$L(t)^{\times}=(S[x_{1}^{\pm},x_{2}^{\pm}, \cdots,x_{n-1}^{\pm}][x_{n}^{\pm}])^{\times}= \{wx_{n}^{r_n}|w\in S[x_{1}^{\pm},x_{2}^{\pm}, \cdots,x_{n-1}^{\pm}]^\times, r_n\in \mathbb{Z}\} $ \\$ =
\{sx_{1}^{r_{1}}x_{2}^{r_{2}}\cdots x_{n}^{r_{n}}|s\in S^{\times}, r_1,\cdots,r_n\in \mathbb{Z}\}.$
\end{proof}
\begin{proposition}\label{A(t)}
For any seed $t=(\textbf{x,F})$ of $\mathcal{F}$, the unit group of $\mathcal{A}(t)$ is $S^{\times}$.
\end{proposition}
\begin{proof}
Let $a\in \mathcal{A}(t)^{\times}$. By the Laurent phenomenon, we have $\mathcal{A}(t)\subseteq L(t)$.
Then $a\in L(t)^{\times}$. By Lemma \ref{L(t)}, there exist $a_{1},a_{2},\cdots, a_{n}\in \mathbb{Z}$ and $s_{1}\in S^{\times}$ such that
$$a=s_{1}x_{1}^{a_{1}}\cdots x_{k}^{a_{k}}\cdots x_{n}^{a_{n}}.$$
Then we show that $a_{i}=0$ for all $1\leq i\leq n$.

Assume that there is $a_{k}\neq 0$ for some $1\leq k\leq n$. Let $t'= (\textbf{x}',F')=\mu_{k}(\textbf{x},F)$ and $x_{k}^{'}=\mu_{k}(x_{k})$. Then by
Laurent phenomenon, we have $\mathcal{A}(t)\subseteq L(t')$. There exist $b_{1},b_{2},\cdots, b_{n}\in \mathbb{Z}$ and $s_{2}\in S^{\times}$ such that
$$a=s_{2}x_{1}^{b_{1}}\cdots {x_{k}'}^{b_{k}}\cdots x_{n}^{b_{n}}.$$
Without loss of generality, we can assume $b_{k}\geq 0$. If $b_{k}< 0$, we can consider $a^{-1}$.

If $b_{k}=0$, we have
$$s_{1}x_{1}^{a_{1}}\cdots x_{k}^{a_{k}}\cdots x_{n}^{a_{n}}=s_{2}x_{1}^{b_{1}}\cdots x_{k-1}^{b_{k-1}}x_{k+1}^{b_{k+1}} \cdots x_{n}^{b_{n}}$$
where $s_{1},s_{2}\in S^{\times}$. Since $\textbf{x}=\{x_{1},x_{2},\cdots, x_{n}\}$ is a transcendence basis for $\mathcal{F}$ over $Frac(S)$, Laurent monomials in $x_{1},x_{2},\cdots, x_{n}$ are linearly independent in $\mathcal{F}$. Because $a_{k}\neq 0$, it is a contradiction.

If $b_{k}>0$,  according to the definition of mutation of LP algebras, we have
$x_{k}'=\hat{F}_{k}/x_{k}$, where $\hat{F}_{k}=F_{k}/M$, $F_{k}\in S[x_{1}\cdots \hat{x}_{k}\cdots x_{n}]$ is irreducible, $M$ is a monomial in $x_{1},\cdots,x_{k-1},x_{k+1},\cdots,x_{n}.$ Then we have
\begin{equation}\label{1}
 \begin{split}
a&=s_{1}x_{1}^{a_{1}}\cdots x_{k}^{a_{k}}\cdots x_{n}^{a_{n}}\\
&=s_{2}x_{1}^{b_{1}}\cdots x_{k-1}^{b_{k-1}}{x_{k}'}^{b_{k}}x_{k+1}^{b_{k+1}} \cdots x_{n}^{b_{n}}\\
&=s_{2}x_{1}^{b_{1}}\cdots x_{k-1}^{b_{k-1}}({\hat{F}_{k}/x_{k}})^{b_{k}}x_{k+1}^{b_{k+1}} \cdots x_{n}^{b_{n}}.
 \end{split}
 \end{equation}\
 Since all exchange Laurent polynomials are non-trivial and $F_{k}$ is irreducible, thus the right-hand side of Equation $(1)$ is a non-trivial linear combination of at least $b_{k} +1 \geq 2$ pairwise different Laurent monomials. Because the Laurent monomials in $x_{1},x_{2},\cdots, x_{n}$ are linearly independent in $\mathcal{F}$, it is a contradiction.
\end{proof}
\begin{corollary}\label{asso}
For any seed $t=(\textbf{x,F})$ of $\mathcal{F}$, the following hold:

(1) Let $a$ and $b$ be non-zero elements in $\mathcal{A}(t)$.  Then $a$ and $b$  are associate if and only if there exists $s\in S^{\times}$ such that $sa=b$.

(2) Let $x_{k}$ be a cluster variable and $x'_{k}=\mu_{k}(x_{k})$. Then $x_{k}$ and $x'_{k}$ are non-associate.
\end{corollary}
\begin{proof}
(1) It can be directly obtained by Proposition \ref{A(t)}.

(2) By the definition of mutation of a seed, we have $x_{k}'=\hat{F}_{k}/x_{k}$, where $\hat{F}_{k}=F_{k}/M$, $F_{k}\in S[x_{1}\cdots \hat{x}_{k}\cdots x_{n}]$ is irreducible, $M$ is a monomial in $x_{1},\cdots,x_{k-1},x_{k+1},\cdots,x_{n}.$ Therefore, $\hat{F}_{k}\in S[x_{1}^{\pm}\cdots {x}_{k-1}^{\pm}{x}_{k+1}^{\pm}\cdots x_{n}^{\pm}]$.

If $x_{k}$ and $x'_{k}$ are associate, by Corollary \ref{asso}(1), there exists $s\in S^{\times}$ such that $sx_{k}=x'_{k}$, which means $sx_{k}^{2}=\hat{F}_{k}$. Since $\hat{F}_{k}\in S[x_{1}^{\pm}\cdots {x}_{k-1}^{\pm}{x}_{k+1}^{\pm}\cdots x_{n}^{\pm}]$, it is a contradiction. Therefore,
$x_{k}$ and $x'_{k}$ are non-associate.
\end{proof}

\begin{theorem}\label{irre}
For any seed $t=(\textbf{x,F})$ of $\mathcal{F}$, any cluster variable in $\mathcal{A}(t)$ is irreducible.
\end{theorem}
\begin{proof}
First, by Proposition \ref{A(t)},  any cluster variable in $\mathcal{A}(t)$ is non-invertible. Let $t'=(\textbf{x}',\textbf{F}')$ be any seed of $\mathcal{A}(t)$ and cluster
$\textbf{x}'=\{x_{1}',\cdots,x_{k}',\cdots,x_{n}'\}$.
 Assume that cluster variable $x_{k}'$ is not irreducible for some $1\leq k\leq n$. Then $x_{k}'=cd$ for some non-invertible elements $c$ and $d$ in $\mathcal{A}(t)$. According to the Lemma \ref{L(t)}, $x_{k}'\in L(t')^{\times}$. Then $c$ and $d$ are both in $L(t')^{\times}$.
 Then by Lemma \ref{L(t)}, there are $a_{i}, b_{i}\in \mathbb{Z}$, $s_{1}, s_{2}\in S^{\times}$ such that
 $$c=s_{1}(x_{1}')^{a_{1}}\cdots(x_{k}')^{a_{k}}\cdots(x_{n}')^{a_{n}}, d=s_{2}(x_{1}')^{b_{1}}\cdots(x_{k}')^{b_{k}}\cdots(x_{n}')^{b_{n}} $$
 By $x_{k}'=cd$, we get $a_{i}+b_{i}=0$ for all $i\neq k$, $a_{k}+b_{k}=1$.

Assume $a_{i}=0$ for all $i\neq k$, then $c=s_{1}(x_{k}')^{a_{k}}$ and $d=s_{2}(x_{k}')^{b_{k}}$.
 If $a_{k}\leq 0$, then $c\in \mathcal{A}(t)^{\times}$.
 If $a_{k}> 0$, then $b_{k}< 0$, $d\in \mathcal{A}(t)^{\times}$. We get a contradiction in both cases since $c$ and $d$ are non-invertible elements by assumption.

 Assume $a_{i}\neq 0$ for some $1\leq i\leq n$ with $i\neq k$. Let $x_{i}''=\mu_{i}(x_{i}')$. Then we have $x_{i}''=\hat{F}_{i}'/x_{i}'$, where $\hat{F}_{i}'=F_{i}'/M$, $F_{i}'\in S[x_{1}',\cdots, x_{k-1}', x_{k+1}'\cdots x_{n}']$ is irreducible, $M$ is a monomial in $x_{1}',\cdots,x_{k-1}',x_{k+1}',\cdots,x_{n}'.$
 Since $i\neq k$, we have $x_{k}'=x_{k}''$ and $c,d \in L(t'')^{\times}$. Thus, by Lemma \ref{L(t)}, there are $c_{i}, d_{i}\in \mathbb{Z}$, $s_{3}, s_{4}\in S^{\times}$ such that
 $$c=s_{3}(x_{1}')^{c_{1}}\cdots(x_{i}'')^{c_{i}}\cdots(x_{n}')^{c_{n}}, d=s_{4}(x_{1}')^{d_{1}}\cdots(x_{i}'')^{d_{i}}\cdots(x_{n}')^{d_{n}}.$$
 By $x_{k}'=cd$, we get $c_{i}+d_{i}=0$. Without loss of generality, we can assume $c_{i}\geq 0$. If $c_{i}< 0$, we can consider $d$.

 If $c_{i}=0$, we have
 $$c=s_{1}(x_{1}')^{a_{1}}\cdots(x_{i}')^{a_{i}}\cdots(x_{n}')^{a_{n}}=s_{3}(x_{1}')^{c_{1}}\cdots(x_{i-1}')^{c_{i-1}}(x_{i+1}')^{c_{i+1}}\cdots(x_{n}')^{c_{n}}.$$
Since $\textbf{x}'=\{x_{1}',x_{2}',\cdots, x_{n}'\}$ is a transcendence basis for $\mathcal{F}$ over $Frac(S)$, Laurent monomials in $x_{1}',x_{2}',\cdots, x_{n}'$ are linearly independent in $\mathcal{F}$. Because $a_{i}\neq 0$, it is a contradiction.

If $c_{i}> 0$, then
 \begin{equation}\label{2}
 \begin{split}
 c&=s_{1}(x_{1}')^{a_{1}}\cdots(x_{i}')^{a_{i}}\cdots(x_{n}')^{a_{n}}\\
 &=s_{3}(x_{1}')^{c_{1}}\cdots(x_{i-1}')^{c_{i-1}}(x_{i}')^{c_{i}}(x_{i+1}')^{c_{i+1}}\cdots(x_{n}')^{c_{n}}\\
 &=s_{3}(x_{1}')^{c_{1}}\cdots(x_{i-1}')^{c_{i-1}}(\hat{F}_{i}'/x_{i}')^{c_{i}}(x_{i+1}')^{c_{i+1}}\cdots(x_{n}')^{c_{n}}.
  \end{split}
 \end{equation}\
  Since all exchange Laurent polynomials are non-trivial and $F_{i}'$ is irreducible, thus the right-hand side of Equation (2) is a non-trivial linear combination of at least $c_{i} +1 \geq 2$ pairwise different Laurent monomials.  Because the Laurent monomials in $x_{1}',x_{2}',\cdots, x_{n}'$ are linearly independent in $\mathcal{F}$, it is a contradiction.
\end{proof}
Theorem \ref{irre} shows that the irreducibility of cluster variables of LP algebras is similar to that of cluster algebras. However, the difference between their definitions on exchange polynomials and mutations leads to some variations in the proof of  this theorem for LP algebras.
\section{Factorization of LP algebras}
\begin{definition}
Two clusters $\textbf{x}=\{x_{1},\cdots,x_{k},\cdots,x_{n}\}$ and $\textbf{y}=\{y_{1},\cdots,y_{k},\cdots,y_{n}\}$ of a Laurent phenomenon algebra $\mathcal{A}(t)$ are {\bf non-associate} if there are
no $1 \leq i, j \leq n$ such that $x_{i}$ and $y_{j}$ are associate.
\end{definition}
\begin{theorem}\label{factorial}
Let $t'=(\textbf{x}',\textbf{F}')$ and $t''=(\textbf{x}'',\textbf{F}'')$ be two seeds of $\mathcal{F}$, where clusters
$\textbf{x}'=\{x_{1}',\cdots,x_{k}',\cdots,x_{n}'\}$ and $\textbf{x}''=\{x_{1}'',\cdots,x_{k}'',\cdots,x_{n}''\}$ are non-associate clusters of $\mathcal{A}(t)$. Let $A$ be a factorial subalgebra of $\mathcal{A}(t)$ such that
$$\{x_{1}',\cdots,x_{k}',\cdots,x_{n}',x_{1}'',\cdots,x_{k}'',\cdots,x_{n}''\}\cup S\subseteq A.$$
Then we have $A=\mathcal{A}(t)=L(t')\cap L(t'').$
\end{theorem}
\begin{proof}
By Laurent phenomenon, we have $A\subseteq\mathcal{A}(t)\subseteq L(t')\cap L(t'')$.
Next we show $L(t')\cap L(t'')\subseteq A$.

Let $a\in L(t')\cap L(t'')$. Then we have
$$a=\frac{f}{(x_{1}')^{a_{1}}\cdots(x_{i}')^{a_{i}}\cdots(x_{n}')^{a_{n}}}=\frac{g}{(x_{1}'')^{b_{1}}\cdots(x_{i}'')^{b_{i}}\cdots(x_{n}'')^{b_{n}}}$$
where $a_{i}, b_{i}\in \mathbb{Z}_{\geq 0}$ for all $1\leq i\leq n$, $f\in S[x_{1}',\cdots,x_{i}',\cdots,x_{n}']$ and
$g\in S[x_{1}'',\cdots,x_{i}'',\cdots,x_{n}'']$.
Since $x_{i}', x_{i}''\in A$ for any $1\leq i\leq n$ and $S\subseteq A$, we have
$$f(x_{1}'')^{b_{1}}\cdots(x_{i}'')^{b_{i}}\cdots(x_{n}'')^{b_{n}}=g(x_{1}')^{a_{1}}\cdots(x_{i}')^{a_{i}}\cdots(x_{n}')^{a_{n}}$$
in $A$. By Theorem \ref{irre}, the cluster variables $x_{i}'$ and  $x_{i}''$ with $1\leq i\leq n$ are irreducible in $\mathcal{A}(t)$.
Since $x_{i}'$ and  $x_{j}''$ are non-associate for all $1\leq i, j\leq n$, by the factoriality of $A$, we have $(x_{1}')^{a_{1}}\cdots(x_{i}')^{a_{i}}\cdots(x_{n}')^{a_{n}}|f$ in $A$, which means that there is some $b\in A$ such that $f=b(x_{1}')^{a_{1}}\cdots(x_{i}')^{a_{i}}\cdots(x_{n}')^{a_{n}}$. Thus
$$a=\frac{f}{(x_{1}')^{a_{1}}\cdots(x_{i}')^{a_{i}}\cdots(x_{n}')^{a_{n}}}
=\frac{b(x_{1}')^{a_{1}}\cdots(x_{i}')^{a_{i}}\cdots(x_{n}')^{a_{n}}}{(x_{1}')^{a_{1}}\cdots(x_{i}')^{a_{i}}\cdots(x_{n}')^{a_{n}}}
=b.$$
Therefore we complete the proof by showing $a=b\in A$.
\end{proof}
This conclusion is similar to that of cluster algebras. However, in the case of LP algebras, the factorial ring $S$ should be included in the subalgebra $A$ of the LP algebra $\mathcal{A}(t)$, which is different from the proof in the case of cluster algebras.
\begin{corollary}
Assume that $\mathcal{A}(t)$ is factorial. Then for seeds $t=(\textbf{x},\textbf{F})$ and $t'=(\textbf{x}',\textbf{F}')$,

(1) If $\textbf{x}$ and $\textbf{x}'$ are non-associate clusters of $\mathcal{A}(t)$, then $\mathcal{A}(t)=L(t')\cap L(t'').$

(2) If  $t$ and $t'$ are equivalent, we have $\mathcal{A}(t)=\mathcal{U}(t').$
\end{corollary}
\begin{proof}
(1) It can be directly obtained by Theorem \ref{factorial} if we assume $A=\mathcal{A}(t)$.

(2) By the definition of $\mathcal{U}(t')$, we have $\mathcal{A}(t)\subseteq \mathcal{U}(t')$. Next, we show $\mathcal{U}(t')\subseteq \mathcal{A}(t)$.

Let $a\in \mathcal{U}(t')$, $t_{k}''=\mu_{k}(t')$ and $x_{k}''=\mu_{k}(x_{k}')$. Then we have
$$a=\frac{f}{(x_{1}')^{a_{1}}\cdots(x_{k}')^{a_{k}}\cdots(x_{n}')^{a_{n}}}=\frac{g_{k}}{(x_{1}')^{b_{1}}\cdots(x_{k}'')^{b_{k}}\cdots(x_{n}')^{b_{n}}}$$
where $f\in S[x_{1}',\cdots,x_{k}',\cdots,x_{n}']$, $g\in S[x_{1}',\cdots,x_{k}'',\cdots,x_{n}']$, $a_{i}, b_{i}\in \mathbb{Z}_{\geq 0}$. Thus,
$$f(x_{1}')^{b_{1}}\cdots(x_{k}'')^{b_{k}}\cdots(x_{n}')^{b_{n}}=g_{k}(x_{1}')^{a_{1}}\cdots(x_{k}')^{a_{k}}\cdots(x_{n}')^{a_{n}}$$
in $\mathcal{A}(t)$. We have $(x_{k}')^{a_{k}}|f(x_{1}')^{b_{1}}\cdots(x_{k}'')^{b_{k}}\cdots(x_{n}')^{b_{n}}$. By Theorem \ref{irre},
the cluster variables $x_{1}',\cdots,x_{k}',x_{k}''\cdots,x_{n}'$ are irreducible in $\mathcal{A}(t)$.
According to Corollary \ref{asso}(2), $x_{k}'$, and $x_{k}''$ are non-associate. Since $\textbf{x}'=\{x_{1}',x_{2}',\cdots, x_{n}'\}$ is a transcendence basis for $\mathcal{F}$ over $Frac(S)$, we get $x_{1}',\cdots, x_{k}',\cdots, x_{n}'$ are non-associate. Therefore $(x_{k}')^{a_{k}}|f$ for all $1\leq k\leq n$ since $\mathcal{A}(t)$ is factorial. Hence we have $(x_{1}')^{a_{1}}\cdots(x_{k}')^{a_{k}}\cdots(x_{n}')^{a_{n}}|f$, which means that there is some $b\in \mathcal{A}(t)$ such that $f=b(x_{1}')^{a_{1}}\cdots(x_{k}')^{a_{k}}\cdots(x_{n}')^{a_{n}}$. Thus
$$a=\frac{f}{(x_{1}')^{a_{1}}\cdots(x_{i}')^{a_{i}}\cdots(x_{n}')^{a_{n}}}
=\frac{b(x_{1}')^{a_{1}}\cdots(x_{k}')^{a_{k}}\cdots(x_{n}')^{a_{n}}}{(x_{1}')^{a_{1}}\cdots(x_{k}')^{a_{k}}\cdots(x_{n}')^{a_{n}}}
=b.$$
Therefore we complete the proof by showing $a=b\in \mathcal{A}(t)$.
\end{proof}

~~~In \cite{DL}, the authors give theorems of upper bounds and lower bounds with respect to LP algebras
under some conditions. More precisely, let $N_{k}$ be the lexicographically first monomial in the irreducible polynomial
$F_{k}$ and $f_{k}(x_{i})$ be the polynomial on $x_{i}$ in $S[x_{2},\cdots,\hat{x}_{i},\cdots,\hat{x}_{k}\cdots,\cdots,x_{n}](x_{i})$
without constant terms in $F_{k}$ for any $i\neq k$. They assume that for a LP seed $(\textbf{x, F})$ of rank $n$, every exchange polynomial $F_{k}$ with $1\leq k\leq n$ satisfies the following conditions, which we call the condition ($\star$):

(1) $\hat{F}_{k}=F_{k}$.

(2) $N_{k}$ is of the form
\begin{align*}
\begin{split}
\textbf{x}^{\textbf{v}_{\textbf{k}}}= \left \{
\begin{array}{lr}
    x_{k+1}^{v_{k+1,k}}\cdots x_{n}^{v_{n,k}}                    & k\neq n\\
   1         &k=n
\end{array}
\right.
\end{split}
\end{align*}
where ${\textbf{v}_{\textbf{k}}}\in \mathbb{Z}_{\geq 0}^{n-k}$ for
$k\in \{1,2,\cdots,n\}$.

(3) When $x_{1}\in F_{k}$ for $k\neq 1$, $F_{k}=N_{k}+f_{1}(k)$.

(4) When $x_{1}\notin F_{k}$ for $k\neq1$ or $2$, if there exists an index $i\in \{2,3, \cdots, n-1\}$ such that $x_{k}\in N_{i}$,
then $F_{k}=N_{k}+f_{k}(x_{i})$.

Recall that in the case of cluster algebras, a seed is \textbf{coprime} if the initial exchange polynomials are pairwise coprime  in $K[x_{1},\cdots,x_{n}]$, where $K$ is a field of characteristic $0$.  It is shown in \cite{DL} that coprimeness of a cluster seed is equivalent to (1) of the condition ($\star$) for LP algebras.
Under the condition ($\star$), it is proved in \cite{DL} that the upper bound coincides with the lower bound.

Now we assume that every exchange polynomial $F_{k}$ with $1\leq k\leq n$ is not constant.

First, we define ideals of the polynomial ring $S[x_{1},\cdots,x_{n}]$.
\begin{definition}
For any $i\in\{1,\cdots,n\}$, we define an ideal\;
$I_{i}=(x_{i}, F_{i})\subseteq S[x_{1},\cdots,x_{n}]$.
\end{definition}
Then we have some properties about the ideals.
\begin{proposition}\label{I}
Let $P\in S[x_{1},\cdots,x_{n}]$. Write $P$ as $P=\sum\limits_{k=0}^{\infty}P_{k}x_{i}^{k}$ for some polynomials
$P_{k}\in S[x_{1},\cdots,\hat{x}_{i},\cdots,x_{n}]$ and $i\in\{1,2,\cdots,n\}$. Then
for $a_{i}\in \mathbb{N}$, $P\in I_{i}^{a_{i}}$ holds if and only if $F_{i}^{a_{i}-k}|P_{k}$ for all $0\leq k\leq a_{i}$.
\end{proposition}
\begin{proof}
``if": It is obvious by the definition of $I_{i}^{a_{i}}$.

``only if": Let $P\in I_{i}^{a_{i}}$. Then by definition of $I_{i}^{a_{i}}$, the polynomial $P=\sum\limits_{s=0}^{a_{i}}{A_{s}x_{i}^{s}F_{i}^{a_{i}-s}}$,
where $F_{i}\in S[x_{1},\cdots,\hat{x}_{i},\cdots,x_{n}]$, $A_{s}\in S[x_{1},\cdots,x_{n}]$. The polynomial $A_{s}$ can be written as $A_{s}=\sum\limits^{\infty}_{r=0}{A_{sr}x_{i}^{r}}$, where $A_{sr}\in S[x_{1},\cdots,\hat{x}_{i},\cdots,x_{n}]$.
Therefore, we have
$$P=\sum\limits_{s=0}^{a_{i}}\sum\limits_{r=0}^{\infty}A_{sr}F_{i}^{a_{i}-s}x_{i}^{r+s}.$$
Hence, $P_{k}=\sum\limits_{r+s=k}A_{sr}F_{i}^{a_{i}-s}$, which means $F_{i}^{a_{i}-k}|P_{k}$ for all $0\leq k\leq a_{i}$.
\end{proof}

According to the Proposition \ref{I}, we have  the polynomial $P=\sum\limits_{k=0}^{\infty}P_{k}x_{i}^{k} \in I_{i}$ holds if and only if $F_{i}|P_{0}$.
In particular, we have $x_{j}\notin I_{i}$ for $i\neq j$ since $F_{i}\nmid x_{j}$ by the definition of exchange polynomial of LP algebras.
Besides, we also have $x_{i}\in I_{i}\backslash I_{i}^{2}$.

\begin{proposition}\label{b_{i}}
Let $P, Q\in S[x_{1},\cdots,x_{n}]$. If $PQ \in I_{i}^{a_{i}}$ for $1\leq i\leq n, a_{i}\in\mathbb{Z}_{> 0}$, then there exists
$0\leq b_{i}\leq a_{i}$ such that $P\in I_{i}^{b_{i}}, Q\in I_{I}^{a_{i}-b_{i}}$.
\end{proposition}
\begin{proof}
Since $ I_{i}^{a}\subseteq I_{i}^{b}$ for any $0\leq b\leq a$, we can assume $P\in I_{i}^{u}\backslash I_{i}^{u+1}$, $Q\in I_{i}^{v}\backslash I_{i}^{v+1}$.
Then $PQ\in I_{i}^{u+v}\backslash I_{i}^{u+v+1}$, which means $u+v\geq a_{i}$ by $PQ \in I_{i}^{a_{i}}$. If $u+v\geq a_{i}$, then set $b_{i}=a_{i}$ when $u> a_{i}$, set $b_{i}=u$ when $u\leq a_{i}$. In the former case, it is obvious since $P\in I_{i}^{u}\subseteq I_{i}^{a_{i}}, Q\in I_{i}^{0}=S[x_{1},\cdots,x_{n}]$. In the latter case, we have $P\in I_{i}^{u}= I_{i}^{b_{i}}, Q\in I_{i}^{v}\subseteq I_{i}^{a_{i}-b_{i}}$ since $v\geq a_{i}-u=a_{i}-b_{i}$. Therefore, we only need to show $u+v\geq a_{i}$.

Assume by contradiction that $u+v< a_{i}$. Then $I_{i}^{a_{i}}\subseteq I_{i}^{u+v+1}$. Since $P\in I_{i}^{u}, Q\in I_{i}^{v}$, we have
$$P=\sum\limits_{s=0}^{u}\sum\limits_{r=0}^{\infty}A_{sr}F_{i}^{u-s}x_{i}^{r+s}, ~~Q=\sum\limits_{t=0}^{v}\sum\limits_{k=0}^{\infty}B_{tk}F_{i}^{v-t}x_{i}^{k+t}$$
where $A_{sr},B_{tk}\in S[x_{1},\cdots,\hat{x}_{i},\cdots,x_{n}]$. Then
$$PQ=\sum\limits_{0\leq s\leq u, 0\leq t\leq v,r,k\geq0}A_{sr}B_{tk}F_{i}^{u+v-s-t}x_{i}^{r+s+k+t}.$$
Since $F_{i}^{u+v-s-t}x_{i}^{r+s+k+t}\in I_{i}^{u+v+r+k}$, we have
$$PQ\equiv \sum\limits_{0\leq s\leq u, 0\leq t\leq v}A_{s0}B_{t0}F_{i}^{u+v-s-t}x_{i}^{s+t}.~~~~~~(mod I_{i}^{u+v+1})$$
where $A_{s0},B_{t0}\in S[x_{1},\cdots,\hat{x}_{i},\cdots,x_{n}]$. Since $PQ\in I_{i}^{a_{i}}\subseteq I_{i}^{u+v+1}$,
we have
$$\sum\limits_{0\leq s\leq u, 0\leq t\leq v}A_{s0}B_{t0}F_{i}^{u+v-s-t}x_{i}^{s+t}\in I_{i}^{u+v+1}.$$
By $A_{s0}B_{t0}F_{i}^{u+v-s-t}\in S[x_{1},\cdots,\hat{x}_{i},\cdots,x_{n}]$ and Proposition \ref{I}, we get
$$F_{i}^{u+v+1-l}| \sum\limits_{0\leq s\leq u, 0\leq t\leq v, s+t=l}A_{s0}B_{t0}F_{i}^{u+v-l}$$
for any $0\leq l\leq u+v+1$.
That is, $F_{i}| \sum\limits_{0\leq s\leq u, 0\leq t\leq v, s+t=l}A_{s0}B_{t0}$ for any $0\leq l\leq u+v+1$.
Since $F_{i}$ is irreducible in $S[x_{1},\cdots,x_{n}]$, we have $F_{i}|A_{s0}$ for all $0\leq s\leq u$ or $F_{i}|B_{t0}$ for all $0\leq t\leq v$
which means that $P\in I_{i}^{u+1}$ or $Q\in I_{i}^{v+1}$. It is a contradiction.
\end{proof}

\begin{proposition}\label{L}
We have $\mathcal{L}(t)=S[x_{1},x_{1}',\cdots,x_{n},x_{n}']=\bigcup\limits_{\textbf{a}\in \mathbb{N}^{n}}\{\frac{P}{x_{1}^{a_{1}}\cdots x_{n}^{a_{n}}}|P\in I_{1}^{a_{1}}\cdots I_{n}^{a_{n}}\}$.
\end{proposition}
\begin{proof}
On the one hand, for any $s_{1}, s_{2} \in S$, $a_{1},\cdots,a_{n},b_{1},\cdots,b_{n},c_{1},\cdots,c_{n},d_{1},\cdots,d_{n}\in \mathbb{Z}_{\geq0}$,
\begin{equation*}
 \begin{split}
&s_{1}x_{1}^{a_{1}}x_{1}'^{b_{1}}x_{2}^{a_{2}}x_{2}'^{b_{2}}\cdots x_{n}^{a_{n}}x_{n}'^{b_{n}}
+s_{2}x_{1}^{c_{1}}x_{1}'^{d_{1}}x_{2}^{c_{2}}x_{2}'^{d_{2}}\cdots x_{n}^{c_{n}}x_{n}'^{d_{n}}\\
=&\frac{s_{1}x_{1}^{a_{1}}F_{1}^{b_{1}}x_{2}^{a_{2}}F_{2}^{b_{2}}\cdots x_{n}^{a_{n}}F_{n}^{b_{n}}}{x_{1}^{b_{1}}x_{2}^{b_{2}}\cdots x_{n}^{b_{n}}}
+\frac{s_{2}x_{1}^{c_{1}}F_{1}'^{d_{1}}x_{2}^{c_{2}}F_{2}^{d_{2}}\cdots x_{n}^{c_{n}}F_{n}^{d_{n}}}{x_{1}^{d_{1}}x_{2}^{d_{2}}\cdots x_{n}^{d_{n}}}\\
=&\frac{s_{1}x_{1}^{a_{1}+d_{1}}F_{1}^{b_{1}}x_{2}^{a_{2}+d_{2}}F_{2}^{b_{2}}\cdots x_{n}^{a_{n}+d_{n}}F_{n}^{b_{n}}
+s_{2}x_{1}^{c_{1}+d_{1}}F_{1}'^{d_{1}}x_{2}^{c_{2}+d_{2}}F_{2}^{d_{2}}\cdots x_{n}^{c_{n}+d_{n}}F_{n}^{d_{n}}}
{x_{1}^{b_{1}+d_{1}}x_{2}^{b_{2}+d_{2}}\cdots x_{n}^{b_{n}+d_{n}}}\\
\in&\frac{I_{1}^{b_{1}+d_{1}}I_{2}^{b_{2}+d_{2}}\cdots I_{n}^{b_{n}+d_{n}}}{x_{1}^{b_{1}+d_{1}}x_{2}^{b_{2}+d_{2}}\cdots x_{n}^{b_{n}+d_{n}}}.
 \end{split}
 \end{equation*}\
 Therefore $S[x_{1},x_{1}',\cdots,x_{n},x_{n}']\subseteq\bigcup\limits_{\textbf{a}\in \mathbb{N}^{n}}\{\frac{P}{x_{1}^{a_{1}}\cdots x_{n}^{a_{n}}}|P\in I_{1}^{a_{1}}\cdots I_{n}^{a_{n}}\}$.

 On the other hand, every element of $\bigcup\limits_{\textbf{a}\in \mathbb{N}^{n}}\{\frac{P}{x_{1}^{a_{1}}\cdots x_{n}^{a_{n}}}|P\in I_{1}^{a_{1}}\cdots I_{n}^{a_{n}}\}$ is a sum of the form
\begin{equation*}
 \begin{split}
 &\frac{\sum\limits_{r_{1}=0}^{a_{1}}A_{r_{1}}x_{1}^{r_{1}}F_{1}^{a_{1}-r_{1}}\sum\limits_{r_{2}=0}^{a_{2}}A_{r_{2}}x_{2}^{r_{2}}F_{2}^{a_{2}-r_{2}}\cdots
 \sum\limits_{r_{n}=0}^{a_{n}}A_{r_{n}}x_{n}^{r_{n}}F_{n}^{a_{n}-r_{n}}}
 {x_{1}^{a_{1}}x_{2}^{a_{2}}\cdots x_{n}^{a_{n}}}\\
 =&\sum\limits_{r_{1}=0}^{a_{1}}A_{r_{1}}x_{1}'^{a_{1}-{r_{1}}}\sum\limits_{r_{2}=0}^{a_{2}}A_{r_{2}}x_{2}'^{a_{2}-r_{2}}\cdots
 \sum\limits_{r_{n}=0}^{a_{n}}A_{r_{n}}x_{n}'^{a_{n}-r_{n}}\\
 \in& S[x_{1},x_{1}',\cdots,x_{n},x_{n}']
  \end{split}
 \end{equation*}\
where $A_{r_{i}}\in S[x_{1},\cdots,x_{n}]$.  It means $\bigcup\limits_{\textbf{a}\in \mathbb{N}^{n}}\{\frac{P}{x_{1}^{a_{1}}\cdots x_{n}^{a_{n}}}|P\in I_{1}^{a_{1}}\cdots I_{n}^{a_{n}}\}\subseteq S[x_{1},x_{1}',\cdots,x_{n},x_{n}']$.
\end{proof}

For a polynomial $P\in S[x_{1},\cdots,x_{n}]$, define $m_{i}(P)$ to be the largest natural number such that $P\in I_{i}^{m_{i}(P)}$, which means
$P\in I_{i}^{m_{i}(P)}\backslash I_{i}^{m_{i}(P)+1}$. In particular ${m_{i}(P)}=0$ when  $P\notin I_{i}$, Besides, define the monomial
$$m(P)=\prod\limits_{1\leq i\leq n}x_{i}^{m_{i}(P)}.$$

\begin{theorem}
If the condition ($\star$) holds and $I_{1}^{a_{1}}\cap\cdots\cap I_{n}^{a_{n}}=I_{1}^{a_{1}}\cdots I_{n}^{a_{n}}$ for all $a_{1},\cdots,a_{n}\in\mathbb{Z}_{\geq0}$, then each irreducible element in
 $\mathcal{A}(t)$ is in one of the following three forms:

 \begin{itemize}\label{IRR}
  \item $sx_{i}$, where $s\in S^{\times}, 1\leq i\leq n$;
  \item all irreducible elements of $S$;
  \item $\frac{P}{m(P)}$, where $P\in S[x_{1},\cdots,x_{n}]$ is irreducible satisfying that  $x_{i}\nmid P$ $(1\leq i\leq n)$ and $h\nmid P$ for any irreducible element $h\in S$.
\end{itemize}

 Consequently, the LP algebra $\mathcal{A}(t)$ is factorial.
\end{theorem}
\begin{proof}
By Proposition \ref{L} and assumption, we have
$$\mathcal{L}=\mathcal{A}(t)=\bigcup\limits_{\textbf{a}\in \mathbb{N}^{n}}\{\frac{P}{x_{1}^{a_{1}}\cdots x_{n}^{a_{n}}}|P\in I_{1}^{a_{1}}\cap\cdots \cap I_{n}^{a_{n}}\}.$$
Assume $P=x_{i}Q\in I_{1}^{a_{1}}\cap\cdots I_{i}^{a_{i}} \cdots\cap I_{n}^{a_{n}}$ for some $a_{i}>0$, $Q\in S[x_{1},\cdots,x_{n}]$. Then
$\frac{P}{x_{1}^{a_{1}}\cdots x_{i}^{a_{i}}\cdots x_{n}^{a_{n}}}=\frac{Q}{x_{1}^{a_{1}}\cdots  x_{i}^{a_{i}-1}\cdots x_{n}^{a_{n}}}$.
Since $x_{j}\notin I_{i}$ for $i\neq j$ and $x_{i}\in I_{i}\backslash I_{i}^{2}$, according to Proposition \ref{b_{i}}, we have
$Q\in I_{1}^{a_{1}}\cap\cdots I_{i}^{a_{i}-1} \cdots\cap I_{n}^{a_{n}}$. It means that
\begin{equation}\label{A}
  \mathcal{A}(t)=\bigcup\limits_{\textbf{a}\in \mathbb{N}^{n}}\{\frac{P}{x_{1}^{a_{1}}\cdots x_{n}^{a_{n}}}|P\in I_{1}^{a_{1}}\cap\cdots \cap I_{n}^{a_{n}}, x_{i}\nmid P~for~a_{i}\neq 0\}.
\end{equation}
  From now on, we denote the elements of the above set in (\ref{A}) by $\frac{P}{x^{\textbf{a}}}$ for $\textbf{a}\in \mathbb{N}^{n}$. Then we first show that the irreducible elements of $\mathcal{A}(t)$ are contained in (\ref{A}).

  Let $\frac{P}{x^{\textbf{a}}}$ be an irreducible element of $\mathcal{A}(t)$. Assume by contradiction that $P$ is not irreducible in $S[x_{1},\cdots,x_{n}]$.
  We have $P=QW$ for $Q,W\in S[x_{1},\cdots,x_{n}]\backslash S$.

  If $Q=x_{i}$ for some $i\neq j$, according to Proposition \ref{b_{i}}, we have $W\in I_{1}^{a_{1}}\cap\cdots I_{i}^{a_{i}} \cdots\cap I_{n}^{a_{n}}$.
  Therefore
  $\frac{P}{x^{\textbf{a}}}=\frac{W}{x^{\textbf{a}}}x_{i}$.
  When $\frac{W}{x^{\textbf{a}}}=s\in S^{\times}$, we get $\frac{P}{x^{\textbf{a}}}=sx_{i}$.
  When $\frac{W}{x^{\textbf{a}}}=s\notin S^{\times}$, $\frac{P}{x^{\textbf{a}}}$ is not irreducible in $\mathcal{A}(t)$. It is a contradiction.

  If $P$ is not divisible by any $x_{i}$, then by Proposition \ref{b_{i}}, there exist $\textbf{b,c}\in\mathbb{N}^{n}$ such that $\textbf{b}+\textbf{c}=\textbf{a}$ and
  $$\frac{P}{x^{\textbf{a}}}=\frac{Q}{x^{\textbf{b}}}\frac{W}{x^{\textbf{c}}}.$$
  Since $\frac{P}{x^{\textbf{a}}}$ is irreducible in $\mathcal{A}(t)$, we have $\frac{Q}{x^{\textbf{b}}}=s_{1}\in S^{\times}$ or $\frac{W}{x^{\textbf{c}}}=s_{2}\in S^{\times}$. Then  $Q=s_{1}{x^{\textbf{b}}}$ or $W=s_{2}{x^{\textbf{c}}}$.
  Since $P$ is not divisible by any $x_{i}$, we get $\textbf{b}=0$ or $\textbf{c}=0$. Hence $Q=s_{1}$ or $W=s_{2}$. It is a contradiction since
  $Q,W\in S[x_{1},\cdots,x_{n}]\backslash S$. Therefore, we can assume $P$ is irreducible in $S[x_{1},\cdots,x_{n}]$.

  If $P$ is divisible by some irreducible element $s$ in $S$, we have $P=sQ$ and $\frac{P}{x^{\textbf{a}}}=s\frac{Q}{x^{\textbf{a}}}$.
  Since $\frac{P}{x^{\textbf{a}}}$ is irreducible in $\mathcal{A}(t)$, the element $\frac{Q}{x^{\textbf{a}}}$ must be invertible in $\mathcal{A}(t)$.
  By Proposition \ref{A(t)}, we get $\frac{Q}{x^{\textbf{a}}}=s_{1}\in S^{\times}=\mathcal{A}(t)^{\times}$, which means $P$ is  irreducible in $S$.

  By definition of $m_{i}(P)$ and $m(P)$, we have $P\in I_{i}^{m_{i}(P)}\backslash I_{i}^{m_{i}(P)+1}$. Then $a_{i}\leq m_{i}(P)$ for all $1\leq i\leq n$
  and
  $$\frac{P}{x^{\textbf{a}}}=\frac{P}{m(P)}x_{1}^{m_{1}(P)-a_{1}}\cdots x_{n}^{m_{n}(P)-a_{n}}.$$
  Since $\frac{P}{x^{\textbf{a}}}$ is irreducible in $\mathcal{A}(t)$, we have $a_{i}= m_{i}(P)$ for all $1\leq i\leq n$. Then any irreducible
  element in $\mathcal{A}(t)$ which is not an irreducible element in $S$ and not associated to $x_{i}$ for all $1\leq i\leq n$ has the form $\frac{P}{m(P)}$.
  When $P=sx_{i}$ for some $1\leq i\leq n$, $s\in S^{\times}$, we have $\frac{P}{m(P)}=s\in S^{\times}$.
  Therefore, any irreducible element in $\mathcal{A}(t)$ is of the form (3).

  Next, we show the elements in (\ref{A}) are irreducible in $\mathcal{A}(t)$.
  By Proposition \ref{A(t)}, the elements $sx_{i}$ with $s\in S^{\times}, 1\leq i\leq n$ are indeed irreducible in $\mathcal{A}(t)$.
  Let $s$ be irreducible in $S$. Assume
  $$s=\frac{Q}{x^{\textbf{b}}}\frac{W}{x^{\textbf{c}}}$$
  for some $Q,W \in S[x_{1},\cdots,x_{n}]$, $\textbf{b},\textbf{c}\in \mathbb{N}^{n}$.
  We have $Q=s_{1}\textbf{b}, W=s_{2}\textbf{c}$ with $s_{1}, s_{2}\in S$. Then $s=s_{1}s_{2}$.
  Since $s$ is irreducible in $S$, we get $s_{1}\in S^{\times}$ or $s_{2}\in S^{\times}$. It means that $s$ is irreducible in $\mathcal{A}(t)$.

  Suppose $P$ is irreducible in $S[x_{1},\cdots,x_{n}]$ and not divisible by any irreducible elements in $S$.
  Let
  $$\frac{P}{m(P)}=\frac{P}{\textbf{x}^{\textbf{a}}}=\frac{Q}{\textbf{x}^{\textbf{b}}}\frac{W}{\textbf{x}^{\textbf{c}}}$$
  where $\textbf{a}=(m_{1}(P),\cdots,m_{n}(P)), \textbf{b}=(b_{1},\cdots,b_{n}), \textbf{c}=(c_{1},\cdots,c_{n})$.
  When $P=sx_{i}$ with $s\in S^{\times}, 1\leq i\leq n$, we have $\frac{P}{m(P)}=s\in S^{\times}$. So we can assume $P$ is not divisible by any $x_{i}$ with $1\leq i\leq n$. By $\textbf{x}^{\textbf{b+c}}P=\textbf{x}^{\textbf{a}}QW$, we get $\textbf{a}\leq \textbf{b+c}$.
  If $x_{i}\mid Q$ for some $1\leq i\leq n$, we have $b_{i}=0, c_{i}\geq a_{i}, Q=x_{i}^{c_{i}-a_{i}}Q_{1}$ with $x_{i}\nmid Q_{1}$.
  Then $W\in I_{i}^{c_{i}}\subseteq I_{i}^{a_{i}}$, $\frac{P}{x_{i}^{a_{i}}}=x_{i}^{c_{i}-a_{i}}Q_{1}\frac{W}{x_{i}^{a_{i}}}$.
  It means that we can assume $Q$ is not divisible by $x_{i}$ for all $1\leq i\leq n$.
  Similarly, we also assume $W$ is not divisible by $x_{i}$ for all $1\leq i\leq n$. Therefore, $\textbf{a}=\textbf{b+c}, P=QW$.
  Since $P$ is irreducible in $S[x_{1},\cdots,x_{n}]$ and is not divisible by  any irreducible elements in $S$, we have $Q\in S^{\times}$,
  $\textbf{b}= \textbf{0}$ or  $W\in S^{\times}$,  $\textbf{c}= \textbf{0}$. Hence, $\frac{P}{m(P)}$ is  irreducible in $\mathcal{A}(t)$.

 Finally, we need to prove that $\mathcal{A}(t)$ is factorial.
  First, by Proposition \ref{b_{i}}, any element in $\mathcal{A}(t)$ can be represented as the product of (\ref{A}). That is,
  every element in $\mathcal{A}(t)$ is a product of irreducible elements and invertible elements in $\mathcal{A}(t)$.
  Second, we show the factorization is unique.

  Assume
  $$s_{1}\cdots s_{u}\textbf{x}^{\textbf{b}}\frac{Q_{1}}{m(Q_{1})}\cdots \frac{Q_{r}}{m(Q_{r})}=
  t_{1}\cdots t_{v}\textbf{x}^{\textbf{c}}\frac{W_{1}}{m(W_{1})}\cdots \frac{W_{p}}{m(W_{p})}$$
  where $s_{1},\cdots, s_{u}, t_{1},\cdots, t_{v}\in Irr(S)$, $Q_{1},\cdots,Q_{r},W_{1},\cdots,W_{p}$ are irreducible in
  $S[x_{1},\cdots, x_{n}]$ and not divisible by $x_{i}$. Then $r=p$, $Q_{i}$ and $W_{j}$ are associated.
  Without loss of generality, we assume $Q_{i}$ and $W_{i}$ are associated in $S[x_{1},\cdots, x_{n}]$ for all $1\leq i\leq r$. Then
  $m(Q_{i})=m(W_{i})$ with $1\leq i\leq r$, $\textbf{b}=\textbf{c}$ and $s_{1}\cdots s_{u}= t_{1}\cdots t_{v}$. By the unique decomposition of $S$, we have
  $u=v$, $s_{i}$ and $t_{i}$ are associated in $S$ for all $1\leq i\leq u$.
  Therefore, $\mathcal{A}(t)$ is factorial.
\end{proof}
Since the LP algebras lack the notion of acyclicity and seed coprimeness, we use the condition ($\star$) in \cite{DL} to replace the acyclicity and coprimeness. Besides, the description of irreducible elements in LP algebras differs slightly from that in cluster algebras.
\section{Factorization of  upper LP algebras}
~~~Similar to the previous proofs, the following results also hold in upper LP algebras.
\begin{proposition}
For any seed  $t=(\textbf{x,F})$ of $\mathcal{F}$, the unit group of $\mathcal{\bar{A}}(t)$ is $S^{\times}$.
\end{proposition}
\begin{proposition}
For any seed $t=(\textbf{x,F})$ of $\mathcal{F}$, any cluster variable in $\mathcal{\bar{A}}(t)$ is irreducible.
\end{proposition}

In \cite{upper}, the authors apply the valuation pairing to obtain many results concerning factoriality of upper cluster algebras, and we use a similar method to consider the ring theoretic properties in upper LP algebras.
\begin{definition}
Let $\mathcal{\bar{A}}$ be an upper LP algebra and $\mathcal{X}=\bigcup_{t\in \mathbb{T}_{n}} X(t)=\{x_{i;t}\mid t\in \mathbb{T}_{n}, 1\leq i\leq n\}$
the set of cluster variables of $\mathcal{\bar{A}}$. The pairing
\begin{equation}
 \begin{split}
(-\parallel-)_{v}:&\mathcal{X} \times \mathcal{\bar{A}}\rightarrow \mathbb{N}\cup \{\infty\}\\
 &(x_{i;t},a)\mapsto max\{s\in \mathbb{N}\mid \frac{a}{x_{i;t}^{s}}\in \mathcal{\bar{A}}\}
  \end{split}
 \end{equation}\
 is called the {\bf{valuation pairing}} on  $\mathcal{\bar{A}}$.
\end{definition}
The authors proved some basic properties of valuation pairs on upper cluster algebras in \cite{upper}. We can prove that these results hold for upper
LP algebras similarly.
\begin{proposition}\label{valu}
Let $\mathcal{\bar{A}}$ be an upper LP algebra and $t_{0}$ a seed of $\mathcal{\bar{A}}$. Let $a,b\in \mathcal{\bar{A}}$. The following hold:

(i) If $\frac{a}{x_{k;t_{0}}^{s}}\notin \mathcal{\bar{A}}$, then $\frac{a}{x_{k;t_{0}}^{s+1}}\notin \mathcal{\bar{A}}$.

(ii)If $a\neq 0$, then there exists $s>0$ such that $\frac{a}{x_{k;t_{0}}^{s}}\notin \mathcal{\bar{A}}$.

(iii) $a\neq 0$ if and only if $(x_{i;t_{0}}\parallel a)_{v}< \infty$.

(iv) $(x_{k;t_{0}}\parallel a+b)_{v}\geq min\{(x_{k;t_{0}}\parallel a)_{v},(x_{k;t_{0}}\parallel b)_{v}\}$.

(v) For any $s\geq 0$, we have $(x_{k;t_{0}}\parallel x_{k;t_{0}}^{s}a)_{v}=s+(x_{k;t_{0}}\parallel a)_{v}$.
\end{proposition}
\begin{proof}
(i)(iii)(iv)(v)can be proven by the definition of valuation pair, which is the same as the proof in \cite{upper}. Now we prove (ii).

Since $L(t_{0})=S[x_{1;t_{0}}^{\pm},\cdots,x_{n;t_{0}}^{\pm}]=S[x_{1;t_{0}}^{\pm},\cdots,\hat{x}_{k;t_{0}},\cdots,x_{n;t_{0}}^{\pm}][x_{k;t_{0}}^{\pm}]$,
the element in $\mathcal{\bar{A}}$ can be written as
$$a=\sum_{m\in \mathbb{Z}}a_{m}x_{k;t_{0}}^{m}$$
where $a_{m}\in S[x_{1;t_{0}}^{\pm},\cdots,\hat{x}_{k;t_{0}},\cdots,x_{n;t_{0}}^{\pm}]$. Since $a\neq 0$, there exists some $m_{i}$ such that $a_{m_{i}}\neq 0$.
Let $t'=\mu_{k}(t_{0})$. By Lemma \ref{mutation}, after mutating twice at vertex $k$, it returns to the original cluster variable. Then
\begin{align*}
\begin{split}
x_{i;t_{0}}= \left \{
\begin{array}{ll}
 x_{i;t'},                    & if~i\neq k\\
 \frac{\hat{F}_{k;t_{0}}}{x_{k;t'}},     & if~ i=k
\end{array}
\right.
\end{split}
\end{align*}
where $\hat{F}_{k;t_{0}}\in S[x_{1;t_{0}}^{\pm},\cdots,\hat{x}_{k;t_{0}},\cdots,x_{n;t_{0}}^{\pm}]$ is an exchange Laurent polynomial.

Since $\hat{F}_{k;t_{0}} \notin S$ and $F_{k;t_{0}}$ is irreducible in $S[x_{1;t_{0}},\cdots,x_{n;t_{0}}]$, $\hat{F}_{k;t_{0}}$ is irreducible in $S[x_{1;t_{0}}^{\pm},\cdots,\hat{x}_{k;t_{0}},\cdots,x_{n;t_{0}}^{\pm}]$. Since $S[x_{1;t_{0}}^{\pm},\cdots,\hat{x}_{k;t_{0}},\cdots,x_{n;t_{0}}^{\pm}]$ is factorial, there must exist some $s_{i}\in\mathbb{N}$  large enough such that
$$\frac{a_{m_{i}}}{F_{k;t_{0}}^{s_{i}}}\notin S[x_{1;t_{0}}^{\pm},\cdots,\hat{x}_{k;t_{0}},\cdots,x_{n;t_{0}}^{\pm}].$$
Set $s=m_{i}+s_{i}$. Then
\begin{equation*}
 \begin{split}
\frac{a}{x_{k;t_{0}}^{s}}
=&\sum_{m\in \mathbb{Z}}a_{m}\frac{x_{k;t_{0}}^{m}}{x_{k;t_{0}}^{s}}=\sum_{m\in \mathbb{Z}}a_{m}x_{k;t_{0}}^{m-s}
=\sum_{m\in \mathbb{Z}}a_{m}(\frac{\hat{F}_{k;t_{0}}}{x_{k;t'}})^{m-s}\\
=&\sum_{m\in \mathbb{Z}}a_{m}\hat{F}_{k;t_{0}}^{m-s}x_{k;t'}^{s-m}=\sum_{m\in \mathbb{Z},m\neq m_{i}}a_{m}\hat{F}_{k;t_{0}}^{m-s}x_{k;t'}^{s-m}+\frac{a_{m_{i}}}{F_{k;t_{0}}^{s_{i}}}x_{k;t'}^{s_{i}}\\
&\notin S[x_{1;t'}^{\pm},\cdots,x_{n;t'}^{\pm}].
 \end{split}
 \end{equation*}\
So $\frac{a}{x_{k;t_{0}}^{s}}\notin \mathcal{\bar{A}}$. Therefore there exists an $s>0$ that satisfies the condition.
\end{proof}
Then we obtain the factorization of the upper LP algebras when the exchange polynomials are consistent with their exchange Laurent polynomials.
Firstly, we introduce the following two lemmas.
\begin{lemma} \label{reduc}
Assume that all seeds  of a LP algebra $\mathcal A$ satisfy the condition that their exchange polynomials are equal to the corresponding exchange Laurent polynomials. Let $\mathcal{\bar{A}}$ be  the upper LP algebra of $\mathcal A$ and $0\neq a\in\mathcal{\bar{A}}$, $b=x_{1;t_{0}}^{m_{1}}\cdots x_{n;t_{0}}^{m_{n}}$ a cluster
monomial in $t_{0}$. Then the following statements hold:

(i) $\frac{a}{x_{k;t_{0}}^{s}}\in \mathcal{\bar{A}}$ if and only if $\frac{a}{x_{k;t_{0}}^{s}}\in L(t_{k})$, where $t_{k}=\mu_{k}(t_{0}), L(t_{k})=S[x_{1;t_{k}}^{\pm},\cdots,x_{n;t_{k}}^{\pm}]$.

(ii) $(x_{k;t_{0}}\parallel a)_{v}=max\{s\in \mathbb{N}\mid \frac{a}{x_{k;t_{0}}^{s}}\in  L(t_{k})\}$.

(iii) $(x_{k;t_{0}}\parallel ab)_{v}=m_{k}+(x_{k;t_{0}}\parallel a)_{v}$.
\end{lemma}
\begin{proof}
(i) By  Corollary \ref{A=U}, we have $\mathcal{\bar{A}}=\mathcal{U}(t_{0})=\bigcap_{i=0}^{n}L(t_{i})$. According to the mutation formula, for $i\in\{0,1,\cdots,n\}\backslash \{k\}$��$x_{k;t_{0}}$  is the cluster variable in $L(t_{i})$, which means $\frac{a}{x_{k;t_{0}}^{s}}\in L(t_{i})$. Then
 $\frac{a}{x_{k;t_{0}}^{s}}\in \mathcal{\bar{A}}$ if and only if $\frac{a}{x_{k;t_{0}}^{s}}\in L(t_{k})$.

 (ii) According to (i) and the definition of valuation pairs, we can get (ii).
 (iii) By Lemma \ref{L(t)}, $x_{1;t_{0}}^{m_{1}}\cdots x_{k-1;t_{0}}^{m_{k-1}}x_{k+1;t_{0}}^{m_{k+1}}\cdots x_{n;t_{0}}^{m_{n}}\in L(t_{k})^{\times}$. According to (ii) and Proposition \ref{valu}, we have
 \begin{equation*}
 \begin{split}
(x_{k;t_{0}}\parallel ab)_{v}=&(x_{k;t_{0}}\parallel \frac{ab}{x_{1;t_{0}}^{m_{1}}\cdots x_{k-1;t_{0}}^{m_{k-1}}x_{k+1;t_{0}}^{m_{k+1}}\cdots x_{n;t_{0}}^{m_{n}}})_{v}\\
=&(x_{k;t_{0}}\parallel ax_{k;t_{0}}^{m_{k}})_{v}\\
=& m_{k}+(x_{k;t_{0}}\parallel a)_{v}.
 \end{split}
 \end{equation*}\
\end{proof}
\begin{lemma}\cite{ELS}\label{class group}
Let $R$ be a domain and $T \subseteq R\backslash \{0\}$ a
multiplicative set generated by prime elements. Then $R$ is factorial if and only if the localization $T^{-1}R$ is.
\end{lemma}
\begin{lemma}\label{1}
For a LP algebra $\mathcal A$, any initial cluster variable $x_{k;t_{0}}$ is prime in $L(t_{k})$.
\end{lemma}
\begin{proof}
Because the polynomial ring $S[x_{1;t_{k}},\cdots,x_{n;t_{k}}]$ is factorial, the set of irreducible elements in the ring is consistent with the set of prime elements. By the definition of exchange polynomials, $F_{k;t_{0}}$ is irreducible in $S[x_{1;t_{k}},\cdots,x_{n;t_{k}}]$, thus $F_{k;t_{0}}$ is prime in $S[x_{1;t_{k}},\cdots,x_{n;t_{k}}]$.
According to the mutation formula of LP algebras, we have $F_{k;t_{0}}=x_{k;t_{0}}x_{k;t_{k}}M_{k}$, where
$$M_{k}=x_{1;t_{0}}^{a_{1}}\cdots x_{k-1;t_{0}}^{a_{k-1}}x_{k+1;t_{0}}^{a_{k+1}}\cdots x_{n;t_{0}}^{a_{n}}$$
is a cluster monomial with respect to $x_{1;t_{0}},\cdots, x_{k-1;t_{0}},x_{k+1;t_{0}},\cdots,x_{n;t_{0}}$. Since $x_{k;t_{k}}M_{k}$ is invertible in $L(t_{k})$, cluster variable $x_{k;t_{0}}$ is prime in $L(t_{k})$ if and only if $F_{k;t_{0}}$  is prime in $L(t_{k})$. Because $L(t_{k})=S[x_{1;t_{k}}^{\pm},\cdots,x_{n;t_{k}}^{\pm}]$ and $x_{i;t_{k}}\nmid F_{k;t_{0}}$, we know that $F_{k;t_{0}}$ is prime in $L(t_{k})$ if and only if $F_{k;t_{0}}$ is prime in $S[x_{1;t_{k}},\cdots,x_{n;t_{k}}]$.
\end{proof}
\begin{lemma}\label{2}
Assume that all seeds  of a LP algebra $\mathcal A$ satisfy the condition that their exchange polynomials are equal to the corresponding exchange Laurent polynomials. Let $\mathcal{\bar{A}}$ be the upper LP algebra of $\mathcal A$. Then the following statements hold and are equivalent:

(i) Any initial cluster variable $x_{k;t_{0}}$ is prime in $L(t_{k})$.

(ii) Any initial cluster variable $x_{k;t_{0}}$ satisfies
$(x_{k;t_{0}}\parallel ab)_{v}=(x_{k;t_{0}}\parallel a)_{v}+(x_{k;t_{0}}\parallel b)_{v}.$
for any non-zero elements $a,b\in\mathcal{\bar{A}}$.

(iii) Any initial cluster variable $x_{k;t_{0}}$ is prime in $\mathcal{\bar{A}}$.

(iv) $\mathcal{\bar{A}}$ is factorial.
\end{lemma}
\begin{proof}

 (ii)$\Rightarrow$ (iii) Suppose that $x_{k;t_{0}}\mid ab$ for $0\neq a,b\in \mathcal{\bar{A}}$. If $x_{k;t_{0}}\nmid a$ and $x_{k;t_{0}}\nmid b$, then
  $$(x_{k;t_{0}}\parallel a)_{v}=(x_{k;t_{0}}\parallel b)_{v}=0. $$
  So
  $$(x_{k;t_{0}}\parallel ab)_{v}=(x_{k;t_{0}}\parallel a)_{v}+(x_{k;t_{0}}\parallel b)_{v}=0.$$
  We have $x_{k;t_{0}}\nmid ab$, which contradicts $x_{k;t_{0}}\mid ab$. Therefore $x_{k;t_{0}}\mid ab$ can lead to $x_{k;t_{0}}\mid a$ or $x_{k;t_{0}}\mid b$.

  (iii) $\Rightarrow$ (ii) Suppose $(x_{k;t_{0}}\parallel ab)_{v}=s$. We have $\frac{ab}{x_{k;t_{0}}^{s}}\in \mathcal{\bar{A}}$, $\frac{ab}{x_{k;t_{0}}^{s+1}}\notin \mathcal{\bar{A}}$. Since $x_{k;t_{0}}$ is prime in $\mathcal{\bar{A}}$, there exists $0\leq s_{1}\leq s$
 such that $\frac{a}{x_{k;t_{0}}^{s_{1}}}\in \mathcal{\bar{A}}$, $\frac{a}{x_{k;t_{0}}^{s_{1}+1}}\notin \mathcal{\bar{A}}$ and $\frac{b}{x_{k;t_{0}}^{s-s_{1}}}\in \mathcal{\bar{A}}$, $\frac{b}{x_{k;t_{0}}^{s-s_{1}+1}}\notin \mathcal{\bar{A}}$.
According to the definition of valuation pair, we know that
 $$(x_{k;t_{0}}\parallel a)_{v}=s_{1},~~~~~(x_{k;t_{0}}\parallel b)_{v}=s-s_{1}.$$
 Therefore
 $$(x_{k;t_{0}}\parallel ab)_{v}=(x_{k;t_{0}}\parallel a)_{v}+(x_{k;t_{0}}\parallel b)_{v}.$$

 (i)$\Rightarrow$ (ii)  By Lemma \ref{reduc}(ii), it follows from (iii) $\Rightarrow$ (ii).

  (ii) $\Rightarrow$ (i) First, by $x_{k;t_{0}}x_{k;t_{k}}\notin S$, we have $x_{k;t_{0}}$ is invertible in $L(t_{k})$. Assume $x_{k;t_{0}}$ is not a prime in $L(t_{k})$. Then there exist $a',b'\in L(t_{k})$ such that
  $$x_{k;t_{0}}\mid a'b',x_{k;t_{0}}\nmid a', x_{k;t_{0}}\nmid b'$$
  in $L(t_{k})$.
 Because $a',b'\in L(t_{k})$, there exists a cluster monomial $x_{1;t_{k}}^{v_{1}}\cdots x_{n;t_{k}}^{v_{n}}$  in $t_{k}$ such that
  $$a=x_{1;t_{k}}^{v_{1}}\cdots x_{n;t_{k}}^{v_{n}}a'\in \mathcal{A} \subseteq \mathcal{\bar{A}},~~~b=x_{1;t_{k}}^{v_{1}}\cdots x_{n;t_{k}}^{v_{n}}b'\in \mathcal{A} \subseteq \mathcal{\bar{A}}.$$
  Since the cluster monomial $x_{1;t_{k}}^{v_{1}}\cdots x_{n;t_{k}}^{v_{n}}$  is invertible in $L(t_{k})$, we have
  $$x_{k;t_{0}}\mid ab,x_{k;t_{0}}\nmid a, x_{k;t_{0}}\nmid b$$
  in $L(t_{k})$.
  Then by Lemma \ref{reduc} (ii), we have
  $$(x_{k;t_{0}}\parallel ab)_{v}>0,~(x_{k;t_{0}}\parallel a)_{v}=(x_{k;t_{0}}\parallel b)_{v}=0.$$
  Therefore
  $$(x_{k;t_{0}}\parallel ab)_{v}\neq(x_{k;t_{0}}\parallel a)_{v}+(x_{k;t_{0}}\parallel b)_{v},$$
 which contradicts the condition.

  (iii)$\Rightarrow$ (iv) Let $R$ be the multiplicative set generated by initial cluster variables. According to Laurent phenomenon, we have
  $$R^{-1}\mathcal{\bar{A}}=L(t_{0})=S[x_{1;t_{0}}^{\pm},\cdots,x_{n;t_{0}}^{\pm}],$$
  where $S[x_{1;t_{0}}^{\pm},\cdots,x_{n;t_{0}}^{\pm}]$ is factorial. Since the initial cluster variables $x_{k;t_{0}}$ are prime in $\mathcal{\bar{A}}$, it follows from Lemma \ref{class group} that $\mathcal{\bar{A}}$ is factorial.

  (iv)$\Rightarrow$ (iii) By Theorem \ref{irre}, any initial cluster variable $x_{k;t_{0}}$ is irreducible in $\mathcal{\bar{A}}$. Because $\mathcal{\bar{A}}$ is factorial, any initial cluster variable $x_{k;t_{0}}$  is prime in $\mathcal{\bar{A}}$.
   \end{proof}
   Then, by Lemma \ref{1} and Lemma \ref{2}, we obtain the following result.
    \begin{theorem}
   With the same condition as in Lemma \ref{2}, the following statements hold:

(i) The upper LP algebra $\overline{\mathcal A}$ is factorial.

(ii) Any  cluster variable $x_{k;t}$ satisfies
$(x_{k;t}\parallel ab)_{v}=(x_{k;t}\parallel a)_{v}+(x_{k;t}\parallel b)_{v}$
for $0\not=a,b\in \overline{\mathcal A}$.

(iii) Any cluster variable $x_{k;t}$ is prime in  $\overline{\mathcal A}$.
   \end{theorem}
 In \cite{upper}, it is proved that full rank and primitive upper cluster algebras are factorial. In the  result of this paper, we prove the factorization of upper LP algebras by adjusting the condition that $\hat{F}_{k}=F_{k}$ for all seeds.
   \begin{corollary}
   Assume that all seeds   of a LP algebra $\mathcal A$  satisfy the condition that their exchange polynomials are equal to the corresponding exchange Laurent polynomials.  Let $t$ be a seed of $\mathcal{A}$ and  $\mathcal{\bar{A}}$ be the upper LP algebra of $\mathcal A$.
  Then,

    (i) The cluster variable $x_{k;t}$ satisfies
$(x_{k;t}\parallel ab)_{v}=(x_{k;t}\parallel a)_{v}+(x_{k;t}\parallel b)_{v}$
for any non-zero elements $a,b\in\mathcal{\bar{A}}$.

   (ii) The cluster variable $x_{i;t}$ $(i=1,2,\cdots,n)$ is prime in $\mathcal{\bar{A}}$.
   \end{corollary}
   By Theorem \ref{factorial}, we obtain the following result.
   \begin{theorem}
   Assume that all seeds  of a LP algebra $\mathcal A$ satisfy the condition that their exchange polynomials are equal to the corresponding exchange Laurent polynomials. Let  $t$ and $t'$ be disjoint seeds of $\mathcal{A}$ and $\mathcal{\bar{A}}$ be the upper LP algebra of $\mathcal A$. Then $\mathcal{\bar{A}}=L(t)\cap L(t')$, where $L(t)=S[x_{1;t}^{\pm},\cdots,x_{n;t}^{\pm}]$, $L(t')=S[x_{1;t'}^{\pm},\cdots,x_{n;t'}^{\pm}]$.
   \end{theorem}
 \begin{definition}
 Let $t$ be a seed of a LP algebra $\mathcal{A}$ and  $\mathcal{\bar{A}}$ be the upper LP algebra  of $\mathcal{A}$. Let $a,b,c\in \mathcal{\bar{A}}$ and $a=bc$. If $b$ is a cluster monomial in $t$ and $\frac{c}{x_{k;t}}\notin \mathcal{\bar{A}}$ ($k=1,2,\cdots,n)$, then we call the decomposition $a=bc$ a {\bf local factorization} of  $a$  with respect to $t$.
 \end{definition}
  \begin{proposition}\label{exist}\cite{upper}
  Let $\mathcal{\bar{A}}$ be an upper LP algebra and $t$ a seed of $\mathcal{\bar{A}}$. Then for any $0\neq a\in \mathcal{\bar{A}}$, there exists a local
factorization with respect to $t$.
  \end{proposition}
 \begin{theorem}
 Assume that all seeds  of a LP algebra $\mathcal A$ satisfy the condition that their exchange polynomials are equal to the corresponding exchange Laurent polynomials. Let  $t$ be a seed of $\mathcal{A}$ and $\mathcal{\bar{A}}$ be  the upper LP algebra of $\mathcal A$. Then for any $0\neq a\in \mathcal{\bar{A}}$, there exists a unique local factorization with respect to $t$.
  \end{theorem}
   \begin{proof}
   The existence of local factorization of $a$ with respect to $t$ follows from Proposition \ref{exist}. Now we show the uniqueness.

   If $a=bc$ is a local factorization of $a$ with respect to $t$, where $b=x_{1;t}^{m_{1}}\cdots x_{n;t}^{m_{n}}$ is a cluster  monomial in $t$ and $c$ satisfies $\frac{c}{x_{k;t}}\notin \mathcal{\bar{A}}$ ($k=1,2,\cdots,n)$, then by Lemma \ref{reduc}(iii), we have for any $k=1,\cdots,n$
   $$(x_{k;t}\parallel a)_{v}=(x_{k;t}\parallel bc)_{v}=m_{k}+(x_{k;t}\parallel c)_{v}=m_{k},$$
   which means $m_{k}$ is uniquely determined by $a$. Namely, $b$ is uniquely determined by $a$. Since $\mathcal{\bar{A}}$ is a domain, $c$ is uniquely determined by $a$, which means that the local factorization is unique.
    \end{proof}

\end{document}